\documentclass[11pt, a4paper]{article}
\usepackage{graphicx} 
\usepackage{amsfonts,amsmath,amssymb,amsthm,url,float,enumitem}
\usepackage[hmargin=1.1in,vmargin=1.1in]{geometry}
\usepackage{enumitem}

\newtheorem{theorem}{Theorem}[section]

\newtheorem{lemma}[theorem]{Lemma}

\newcommand{\pts}{\mathcal P}

\newcommand{\tr}{\mathsf{tr}}
\newcommand{\st}{\mathsf{st}}

\newcommand{\G}{{\cal G}}

\newcommand{\hT}{\widehat{{\cal T}}}
\newcommand{\ST}{{\Pi}}

\DeclareMathOperator{\CDT}{\mathrm{CDT}}

\newcommand{\parag}[1]{\vspace{2mm}

\noindent{\bf #1} }

\usepackage{xcolor}
\usepackage{tikz}
\usetikzlibrary{positioning, 
                quotes}

\title{Plane spanning trees via constrained Delaunay triangulations\thanks{
Some work on this project was done as part of the Polymath Jr program, supported by the National Science Foundation award DMS-2341670.}}
\author{
Zhiyuan Ma\thanks{University of Illinois Urbana-Champaign, 601 E.\ John St., Champaign, IL 61820, United States, {\sl zm25@illinois.edu} .}  
\and 
Adam Sheffer\thanks{Baruch College, City University of New York, One Bernard Baruch Way, New York, NY 10010, United States, {\sl adamsh@gmail.com} . Supported by PSC-CUNY Research Awards TRADB-55-232.}
\and
Osman Sinan Ta\c{s}k\i n\thanks{Bo\u{g}azi\c{c}i University, Bebek, 34342 Be\c{s}ikta\c{s}/\.{I}stanbul, Turkey, 
{\sl sinantaskin.42@gmail.com} .}
\and
Youyou Wu\thanks{University of Illinois Urbana-Champaign, 601 E.\ John St., Champaign, IL 61820, United States, {\sl youyou2@illinois.edu} .}
}
\date{}

\begin{document}

\maketitle

\begin{abstract}
We prove that every set of $n$ points in the plane admits $O(88.77^n)$ plane spanning trees, improving upon the previous upper bound of $O(128.242^n)$.
Our approach is based on partitioning the plane spanning trees according to their constrained Delaunay triangulations. 
We then reduce the problem of determining the size of each part to counting
spanning trees of a planar multigraph.
\end{abstract}

\section{Introduction}\label{sec:intro}
In the standard model of a graph, each vertex may be drawn anywhere in the plane.
This is not suitable for many real-world scenarios, where each vertex has a fixed location. 
For example, consider cities on a map.
This issue led to the introduction of \emph{plane graphs}. 
In a plane graph of a point set $\pts$, each vertex is fixed at a point of $\pts$ and the edges are noncrossing line segments. 
Such graphs have several additional names, such as plane geometric graphs and crossing-free geometric graphs.
For further reading, see for example \cite{DeLoera2010,Felsner12,GOThandbook}.

In the work of the research community towards understanding plane graphs, one central question has been: What is the maximum number of plane graphs that can be drawn on $n$ points in the plane?
Many variants of this problem have been carefully studied over the past several decades. 
The focus of this work is on spanning trees. 

Throughout this work, unless stated otherwise, all point sets are in the plane and all graphs are plane. 
For a point set $\pts$, let $\st(\pts)$ be the number of plane spanning trees that can be drawn on $\pts$.
We consider two spanning trees on
$\pts$ to be distinct if their edge sets
differ, even if they are isomorphic.
We set $\st(n) = \max_{|\pts|=n}\st(\pts)$.
In other words, $\st(n)$ is the maximum number of spanning trees that can be drawn on a set of $n$ points. 

For a point set $\pts$, let $\tr(\pts)$ be the number of triangulations of $\pts$ (see Section \ref{sec:Delaunay} for a definition). 
Similarly, we set $\tr(n)=
\max_{|\pts|=n}\tr(\pts)$.
Hoffmann et al.\ \cite{HSSSTW13} proved that $\st(n) = O(4.7022^n \cdot \tr(n))$.
Recently, Gabrielsson, Sheffer, and Sober\'on \cite{GSS27} proved that $\tr(n)=O((300/11)^n) = O(27.\overline{27}^n)$, which led to $\st(n)=O(128.242^n)$.

In the other direction, Huemer and de Mier \cite{HdM15} showed that the double chain point configuration admits $\Omega(12.52^n)$ spanning trees.
This implies that $\st(n)=\Omega(12.52^n)$, leaving a substantial gap between $128.242$ and $12.52$.
For an up-to-date status of these bounds and others, see \url{https://adamsheffer.wordpress.com/numbers-of-plane-graphs/} .

The current work provides an improved upper bound for $st(n)$.

\begin{theorem} \label{th:st}
$\displaystyle \st(n) = O(88.77^n)$.
\end{theorem}

A variety of recent works have studied other properties of plane spanning trees. For example, see \cite{ABBDDHKLLTU24,BKUV25} 
for results on flip distances and \cite{AFFGJW25} for a bound
on the mixing time of the flip chain for point sets in convex position.

Consider a set $\pts$ of $n$ points.
Every spanning tree on $\pts$ is contained
in at least one triangulation of $\pts$.
Thus, a natural approach to obtaining an upper bound for $\st(\pts)$ is to
multiply $\tr(\pts)$ by the
maximum number of spanning trees in a triangulation of $\pts$. 
One disadvantage of this approach
is that a single spanning tree may be contained in many triangulations, leading to substantial overcounting.

Our approach is based on constrained Delaunay triangulations (see Section \ref{sec:Delaunay} for definitions
and discussion). 
When no four points of
$\pts$ are cocircular, we can assign
each spanning tree on $\pts$ to its unique
constrained Delaunay triangulation. 
This avoids the overcounting mentioned in the preceding paragraph. 
Similar ideas were used in \cite{GSS27} to
derive upper bounds on the numbers of
triangulations and plane graphs. 
However, our
analysis differs substantially from that of \cite{GSS27}.

In Section \ref{sec:Delaunay}, we introduce constrained Delaunay triangulations and characterize the spanning trees assigned to a given triangulation.
In Section \ref{sec:MainProof}, we use this characterization
to prove Theorem \ref{th:st}.

\parag{AI usage.} During this research project, we used ChatGPT to discuss mathematical arguments, prepare
figures, and review the manuscript. 
We carefully checked the resulting arguments and take full responsibility for the correctness and completeness of the paper.

\parag{Acknowledgments.} We thank the other members of our Polymath Jr group, including Frederick Chang, Justin Cheong, Sawyer Dilks, Elsa Frankel, Dashiell Finer-Regn, Ash Kiel, Neely Lovvorn, Rafael Perez, and Yanheng Zhou.

\section{Constrained Delaunay triangulations} \label{sec:Delaunay}

\begin{figure}[h]
    \centering
    \includegraphics[width=\linewidth]{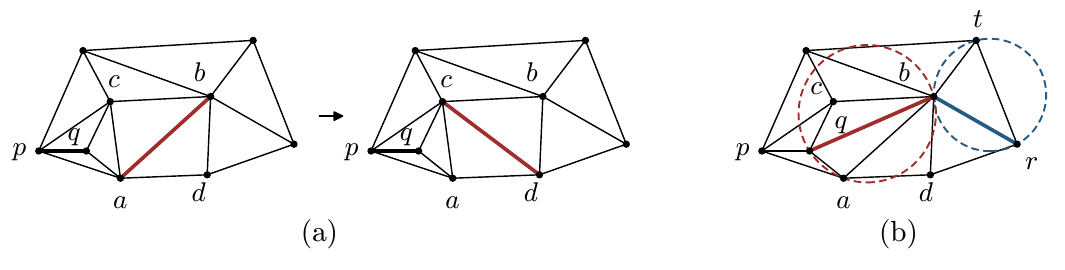}
    \caption{(a) In the triangulation to the left, $(a,b)$ is flippable, but not $(p,q)$. Flipping $(a,b)$ leads to the triangulation in the middle. (b) The edge $(b,r)$ is locally Delaunay, but $(b,q)$ is not.}
    \label{fi:Flips}
\end{figure}

Consider a point set $\pts$ and a plane
graph $T$ on $\pts$. 
We say that $T$ is a
\emph{triangulation} of $\pts$ if it is
maximal under edge inclusion among plane graphs on $\pts$. 
When $\pts$ consists of
at least three points, no three of which are collinear, this is equivalent to requiring that $T$ contain all edges of the convex hull of $\pts$ and that every bounded face of $T$ be a triangle. 
Figure \ref{fi:Flips} shows three triangulations
of the same point set.

Consider an interior edge $e$ of $T$. 
Let $Q$ be the quadrilateral formed by the union of the two triangles of $T$ incident to $e$. 
We say that $e$ is \emph{flippable} if $Q$ is strictly convex.
In this case, \emph{flipping} $e$ consists of replacing it with the other diagonal of $Q$.
See Figure \ref{fi:Flips}(a).

Let $e=(p,q)$ be a flippable edge of $T$, and let
$\triangle pqr$ and $\triangle pqs$ be the two triangles
of $T$ incident to $e$. We say that $e$ is \emph{locally
Delaunay} if $s$ lies outside the open circumdisk of
$\triangle pqr$ (equivalently, if $r$ lies outside the
open circumdisk of $\triangle pqs$). 
See Figure \ref{fi:Flips}(b).

\begin{figure}[h]
    \centering
    \includegraphics[width=0.66\linewidth]{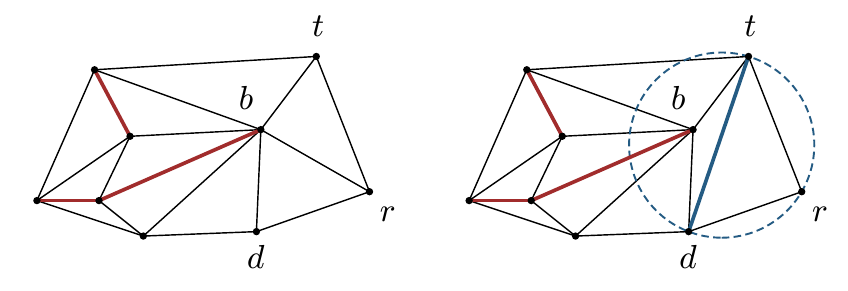}
    \caption{Two triangulations containing a graph $G$ consisting of the red edges. The triangulation to the left is $\CDT(G)$.
    The triangulation to the right is not $\CDT(G)$ since the blue edge is not in $G$ and not legal. }
    \label{fi:constrained}
\end{figure}

Next, let $G$ be a plane graph of $\pts$.
A \emph{constrained Delaunay triangulation} of $G$ 
is a triangulation $T$ on $\pts$ such that
\begin{itemize}[noitemsep,topsep=1mm]
\item Every edge of $G$ is in $T$.
\item Every flippable edge that is in $T$ but not in $G$ is locally Delaunay in $T$. 
\end{itemize}
See Figure \ref{fi:constrained}.
When no four points of $\pts$ are cocircular, each graph $G$ has a unique constrained Delaunay triangulation (for example, see \cite[Section 2.10.3]{CDS13}).
For short, we also refer to it as the CDT of $G$ and write $\CDT(G)$.
We refer to edges of $G$ as \emph{constrained edges} of the CDT.

An edge of $T$ is \emph{legal} if it is not
flippable or if it is locally Delaunay.
Let $F(T)$ denote the set of illegal edges of $T$.
We identify graphs with their edge sets when
writing inclusions such as $F(T)\subset T$,
and allow equality in such inclusions.

\begin{lemma} \label{le:UniqueF}
Let $\pts$ be a point set with no four
cocircular points. 
The map $T\mapsto F(T)$ is injective on the set of triangulations of $\pts$.
\end{lemma}
\begin{proof}
By definition, every edge of $T\setminus F(T)$
is legal. 
Thus, $T$ is the unique CDT of the
graph with vertex set $\pts$ and edge
set $F(T)$.
\end{proof}

We also require the following observation about spanning trees. 

\begin{lemma}\label{lem:CDT-inclusion}
Consider a point set $\pts$ with no four cocircular points, a spanning tree $\tau$ of $\pts$, and a triangulation $T$ of $\pts$ such that $\tau\subseteq T$.
Then $\CDT(\tau)=T$ if and only if
$F(T)\subseteq\tau$.
\end{lemma}
\begin{proof}
By the definition and uniqueness of the constrained Delaunay triangulation, we have that $\CDT(\tau)=T$ if and only if every edge of $T\setminus\tau$ is legal.
By the definition of $F(T)$, this is equivalent to
$F(T)\subseteq\tau$.
\end{proof}

\section{Proof of Theorem \ref{th:st}} \label{sec:MainProof}

Let $\pts$ be a set of $n\geq 3$ points.
We prove that $\st(\pts)=O(88.77^n)$.

Since $\pts$ spans finitely many segments,
a sufficiently small perturbation preserves the disjointness of every pair of disjoint segments.
Thus, such a perturbation cannot decrease
$\st(\pts)$. 
We may therefore
assume that no three points of $\pts$ are
collinear, no four are cocircular, and no two have the same $x$-coordinate. 
In particular, every plane graph on $\pts$ has a unique CDT.

Let $\ST(\pts)$ be the set of spanning trees on $\pts$. 
We partition $\ST(\pts)$ according to the CDT of each spanning tree.
We refer to each part as a \emph{clan} and to the corresponding triangulation as its
\emph{representative}.

By Lemma \ref{lem:CDT-inclusion}, a triangulation $T$ represents a clan if and only if $F(T)$ is acyclic. 
Indeed, $F(T)$ must be contained in every spanning tree of the clan. 
Conversely, if $F(T)$ is acyclic, it can be extended to a spanning tree of $T$.
Let $\hT(\pts)$ denote
the set of all such triangulations.

Fix a triangulation $T\in\hT(\pts)$.
By Lemma \ref{lem:CDT-inclusion}, the clan of $T$ consists of the spanning trees of $T$ containing $F(T)$.
Let $T'$ be the multigraph obtained from $T$ by contracting every edge of $F(T)$ and removing all resulting loops. 
We retain parallel edges as distinct edges.

This contraction induces a bijection between the spanning trees in the clan of $T$ and the spanning trees of $T'$. 
Indeed, the inverse map replaces each edge of a spanning tree of $T'$
with its original edge in $T$ and adds all edges of $F(T)$. 
Denoting the number of spanning trees
of $T'$ by $\st(T')$ and summing
over all clans gives
\begin{equation} \label{eq:STperTri} 
\st(\pts) = \sum_{T\in\hT(\pts)} \st(T'). 
\end{equation}

\paragraph{Studying the multigraphs.}
To bound the sum in \eqref{eq:STperTri}, we first derive an upper bound on the size of each clan. 
For $T\in\hT(\pts)$, let $n_T$ denote the number of vertices of $T'$.
We prove the following lemma in Section \ref{sec:TechnicalLemma}.

\begin{lemma} \label{lem:tau-bound}
Set $\lambda_D=D\cdot e^{\frac{2}{D}-\frac{13}{12}}$.
For every $D>0$, we have that $\displaystyle \st(T')=O\left(e^{4n/D} \lambda_D^{n_T}\right)$.
\end{lemma}

Since $F(T)$ is a forest, contracting its edges gives $n_T=n-|F(T)|$. 
Combining this observation
with Lemma \ref{lem:tau-bound} and \eqref{eq:STperTri} gives
\begin{equation} \label{eq:STintermediate}
 \st(\pts) = O\left(\sum_{T\in\hT(\pts)} e^{4n/D} \lambda_D^{n_T}\right) = O\left(e^{4n/D}\lambda_D^n\cdot \sum_{T\in\hT(\pts)} \lambda_D^{-|F(T)|}\right). 
\end{equation}
It remains to bound the sum on the right-hand side of \eqref{eq:STintermediate}. 
To do so, we rely on a result about
counting left-right perfect matchings.

Consider a set of $N$ points, where $N$ is even. 
Half of the points are designated as \emph{left points}, and the other half as \emph{right points}. 
A \emph{left-right perfect matching} is a set of $N/2$ disjoint noncrossing edges, where the left (right) endpoint
of each edge is a left (right) point.
Sharir and Welzl~\cite[Theorem 4.4]{SW06} proved that the number of such left-right perfect matchings
is $O(5.3793^N)$. We set $\mu=5.3793$.

Let $\G(\pts)$ be the set of plane graphs
on $\pts$. 
For a graph $H\in\G(\pts)$, let $E(H)$ denote its edge set. 
To bound the sum
in \eqref{eq:STintermediate}, we first derive an upper bound on a related sum over all plane graphs on $\pts$.
We will then apply H\"older's inequality to
obtain the desired bound.

\begin{lemma}\label{lem:exp-bound}
Consider $D>0$ and $\alpha\geq 1$ that satisfy $\lambda_D^{\alpha/2}>\mu$. 
Then
\[ \sum_{H\in \mathcal G(P)} \lambda_D^{-\alpha|E(H)|}=O\left((1-\mu/\lambda_D^{\alpha/2})^{-2n}\right). \]
\end{lemma}
\begin{proof}
Our proof is inspired by a related argument
of Sharir and Welzl\cite[Section 5.1]{SW06}
for counting plane spanning cycles.
Recall that the points of $\pts$ have distinct $x$-coordinates. 
Label these points $p_1,\ldots,p_n$ in increasing order of $x$-coordinates.

Consider a graph $H\in\G(\pts)$.
For each $p_i\in\pts$, we define
\begin{align*}
\text{the left degree:}\quad
a_i&=|\{j>i:(p_i,p_j)\in E(H)\}|,\\
\text{the right degree:}\quad
b_i&=|\{j<i:(p_i,p_j)\in E(H)\}|.
\end{align*}
The \emph{degree profile} of $H$ is $(a_1,b_1,a_2,b_2,\ldots,a_n,b_n)$.
When $H$ has $t$ edges, we have that
$\sum_{i=1}^n a_i=\sum_{i=1}^n b_i=t$.

\begin{figure}[h]
    \centering
    \includegraphics[width=0.66\linewidth]{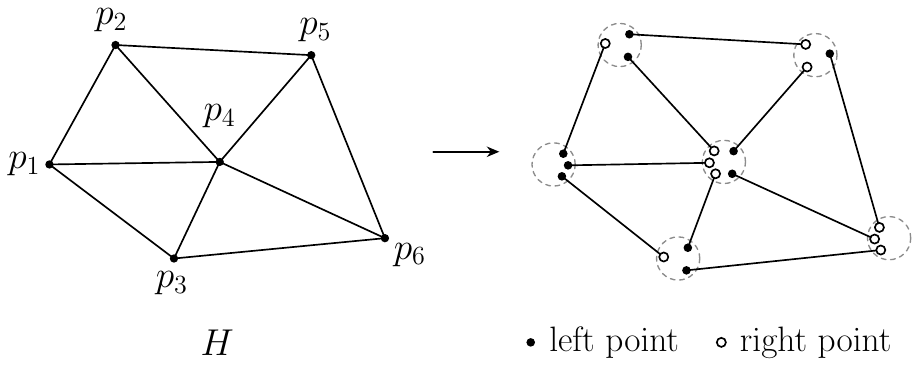}
    \caption{A plane graph $H$ and a corresponding left-right perfect matching.}
    \label{fi:vertex_splitting}
\end{figure}

Fix a degree profile $(a_1,b_1,\ldots,a_n,b_n)$.
We replace each point $p_i$ with $a_i$ left points and $b_i$ right points in a small disk centered at $p_i$, placing all right points to the left of all left points within each disk. 
See Figure \ref{fi:vertex_splitting}.
We choose the disks sufficiently small so that their projections onto the $x$-axis are pairwise disjoint and disjoint edges remain disjoint after the replacement. 
We also require that no three replacement points are collinear and no two have the same $x$-coordinate.

We fix this set of $2t$ points for all graphs with the given degree profile. 
For each such graph $H$, we assign its edges to the corresponding left and right points so as to minimize the sum
of the edge lengths.

We claim that the resulting matching is crossing-free.
Indeed, if two edges cross, the corresponding edges of $H$ must share a vertex $p_i$. 
The two endpoints in the disk centered at $p_i$ must be of the same type, since otherwise the projections of the two
edges onto the $x$-axis would be disjoint.
Exchanging these two endpoints strictly decreases the sum of the edge lengths, by the triangle inequality. 
This contradicts the minimality of
our assignment.

We can recover $H$ from the left-right perfect matching by merging the points in each disk, so distinct graphs with the same degree profile correspond
to distinct matchings. 
Thus, the number of graphs with
a given profile is $O(\mu^{2t})$.

By the stars and bars principle, the number of degree profiles of graphs with $t$ edges is at most $\binom{2n+2t-1}{2t}$. 
Thus, the number of graphs in $\mathcal{G}(\pts)$ with $t$ edges is $O\left(\mu^{2t}\binom{2n+2t-1}{2t}\right)$.
It follows that
\[ \sum_{H\in \mathcal G(P)} \lambda_D^{-\alpha|E(H)|} = O\left(\sum_{t\ge 0} \mu^{2t}\cdot\binom{2n+2t-1}{2t}\cdot \lambda_D^{-\alpha t} \right). \]

Set $r=\mu/\lambda_D^{\alpha/2}$. 
Since $0<r<1$, the generalized binomial theorem implies that
\[
\sum_{t\geq 0}\binom{2n+2t-1}{2t}r^{2t}
\leq \sum_{i\geq 0}\binom{2n+i-1}{i}r^i
=(1-r)^{-2n}.
\]
This completes the proof of the lemma.
\end{proof}

\paragraph{Wrapping up.}
By Lemma \ref{le:UniqueF}, the map $T\mapsto F(T)$ is injective. 
Since each $F(T)$ is the edge set of a plane graph on $\pts$, we have that
\[
    \sum_{T\in \hT(\pts)}\lambda_D^{-\alpha |F(T)|}\leq \sum_{H\in \mathcal{G}(P)}\lambda_D^{-\alpha |E(H)|}.
    \]
Let $D>0$ and $\alpha>1$ satisfy
$\lambda_D^{\alpha/2}>\mu$. 
Applying H\"older's
inequality with exponents
$\alpha/(\alpha-1)$ and $\alpha$, and using
Lemma \ref{lem:exp-bound}, gives
\begin{align*}    
    \sum_{T\in \hT(\pts)} &\lambda_D^{-|F(T)|}
         \le\left(\sum_{T\in \hT(\pts)} 1\right)^{1-1/\alpha}\left(\sum_{T\in \hT(\pts)} \lambda_D^{-\alpha|F(T)|}\right)^{1/\alpha} \\[2mm]
&\quad \le |\hT(\pts)|^{1-1/\alpha} \left(\sum_{H\in \G(\pts)}\lambda_D^{-\alpha|E(H)|}\right)^{1/\alpha} = O\left(|\hT(\pts)|^{1-1/\alpha}(1-\mu/\lambda_D^{\alpha/2})^{-2n/\alpha}\right).
\end{align*}

Combining this bound with \eqref{eq:STintermediate} gives
\begin{align*} 
\st(\pts) = O\left(e^{4n/D}\lambda_D^n\cdot \sum_{T\in\hT(\pts)} \lambda_D^{-|F(T)|}\right) =O\left(e^{4n/D}\lambda_D^n|\hT(\pts)|^{1-1/\alpha}(1-\mu/\lambda_D^{\alpha/2})^{-2n/\alpha}\right). 
\end{align*}

We recall that $\mu=5.3793$ and that $\lambda_D=De^{2/D-13/12}$.
From \cite{GSS27}, we have that $|\hT(\pts)| \le \tr(n)= O((300/11)^n)$.
A numerical search for values of $D$ and $\alpha$
that minimize the exponential base in the above
bound suggests taking $D=9.26$ and $\alpha=4.2$.
For these values, we have that
$\lambda_D^{\alpha/2}>\mu$ and
\[
e^{4/D}\lambda_D
\left(\frac{300}{11}\right)^{1-1/\alpha}
\left(1-\frac{\mu}{\lambda_D^{\alpha/2}}\right)^{-2/\alpha}
<88.77.
\]
This establishes that
$\st(\mathcal{P})=O(88.77^n)$,
as asserted.

\subsection{Proof of Lemma \ref{lem:tau-bound}} \label{sec:TechnicalLemma}

For $T\in\hT(\pts)$, recall that $T'$ is the multigraph obtained by contracting
the edges of $F(T)$ and removing any resulting loops. 
Since $T$ is connected, so is $T'$.
Let $n_T$ denote the number of vertices of $T'$.
\vspace{2mm}

\noindent {\bf Lemma \ref{lem:tau-bound}.}
\emph{Set $\lambda_D=D\cdot e^{\frac{2}{D}-\frac{13}{12}}$.
For every $D>0$, we have that $\displaystyle \st(T')=O\left(e^{4n/D} \lambda_D^{n_T}\right)$.}

\begin{proof}
We first consider the case where every vertex of $T'$ has degree at most two. Since $T'$ is connected, it is either a path or a cycle.
In either case, $\st(T')\leq n_T$.
Since $\lambda_D$ attains its minimum of
$2e^{-1/12}>1$ at $D=2$, the assertion follows.

We may thus fix a vertex $r$ of $T'$ of degree at least three. 
Let $V'$ be the vertex set of $T'$. 
For each $u\in V'$, let $d_u$ denote its degree in $T'$. 
We root every spanning tree
of $T'$ at $r$ and direct its edges towards $r$.

\parag{Random parent choices.}
For each $u\in V'\setminus\{r\}$, we uniformly and independently choose one of the $d_u$ edges incident to $u$ and direct it away from $u$.
We distinguish between parallel edges.
This process has $\prod_{u\in V'\setminus\{r\}}d_u$ equally likely outcomes. 
Each spanning tree of $T'$ corresponds to exactly one such outcome.
In particular, an outcome containing a directed cycle of length two cannot correspond to a spanning tree.

For distinct $u,w\in V'$, let $m_{u,w}$ denote the number of edges between $u$ and $w$.
For each unordered pair $\{u,w\}\subset V'\setminus\{r\}$, let $A_{u,w}$ be the event that $u$ and $w$ choose each other as parents. 
Then $\Pr[A_{u,w}]=\frac{m_{u,w}^2}{d_ud_w}$.

Consider an arbitrary ordering of these events.
For an event $A_{u,w}$, let $B$ be the event that none of the preceding events occur.
Let $B'$ be defined similarly, considering only preceding events $A_{x,y}$ for which
$\{x,y\}\cap\{u,w\}=\emptyset$.
Since $A_{u,w}$ precludes every other event
involving $u$ or $w$ and is independent of $B'$, we have that
\[
\Pr[A_{u,w}\cap B]
=\Pr[A_{u,w}\cap B']
=\Pr[A_{u,w}]\Pr[B']
\geq \Pr[A_{u,w}]\Pr[B].
\]
Consequently,
\[
\Pr[\overline{A_{u,w}}\cap B]
\leq (1-\Pr[A_{u,w}])\Pr[B].
\]
Applying this inequality successively gives
\[
\st(T')
\leq \left(\prod_{u\in V'\setminus\{r\}}d_u\right)
\Pr[\text{no 2-cycle}]
\leq \left(\prod_{u\in V'\setminus\{r\}}d_u\right)
\prod_{\{u,w\}\subseteq V'\setminus\{r\}}
\left(1-\frac{m_{u,w}^2}{d_ud_w}\right).
\]

Combining the above with $1-x\leq e^{-x}$ implies that
\[
\st(T')
\leq \left(\prod_{u\in V'\setminus\{r\}}d_u\right)
\cdot\exp\left(
-\sum_{\{u,w\}\subseteq V'\setminus\{r\}}
\frac{m_{u,w}^2}{d_ud_w}\right).
\]

We note that
\[
\sum_{w\in V'\setminus\{r\}}
\frac{m_{r,w}^2}{d_rd_w}
\leq
\sum_{w\in V'\setminus\{r\}}
\frac{m_{r,w}}{d_r}=1.
\]
Since $d_r\geq 3>e$, we obtain
\begin{align*}
\st(T')
\leq
\left(\prod_{u\in V'\setminus\{r\}}d_u\right)
\cdot\exp\left(
1-\sum_{\{u,w\}\subseteq V'}
\frac{m_{u,w}^2}{d_ud_w}\right)
<
\left(\prod_{u\in V'}d_u\right)
\cdot\exp\left(
-\sum_{\{u,w\}\subseteq V'}
\frac{m_{u,w}^2}{d_ud_w}\right).
\end{align*}

Throughout the remainder of the proof, $\log$ denotes the natural logarithm.
Taking the logarithm of the above bound leads to 
\begin{equation} \label{eq:logst}
\log \st(T') < \sum_{u \in V'} \log d_u - \sum_{\{u,w\} \subset V'} \frac{m_{u,w}^2}{d_u d_w} = \sum_{u \in V'}\log \frac{d_u}{D} + n_T\cdot \log D - \sum_{\{u,w\} \subset V'} \frac{m_{u,w}^2}{d_u d_w}. 
\end{equation}

Applying the inequality $\log y\leq y-1$ with $y=\sqrt{x}$ gives
\[
\log x\leq 2(\sqrt{x}-1)
=x-1-(\sqrt{x}-1)^2
\]
for every $x>0$. 
Applying this inequality with $x=d_u/D$ to each term of the form $\log(d_u/D)$ in \eqref{eq:logst} gives
\begin{equation} \label{eq:LogBound} 
\log \st(T') < \sum_{u \in V'} \frac{d_u}{D}-n_T-\sum_{u \in V'} (\sqrt{d_u/D}-1)^2 + n_T\cdot \log D - \sum_{\{u,w\} \subset V'} \frac{m_{u,w}^2}{d_u d_w}. 
\end{equation}

\parag{Analyzing the sums.}
With \eqref{eq:LogBound} in mind, we set 
\[ M_1 = \sum_{\{u,w\} \subset V'} \frac{m_{u,w}}{\sqrt{d_u d_w}} \qquad \text{ and } \qquad M_2 = \sum_{\{u,w\} \subset V'} \frac{m_{u,w}^2}{d_u d_w}. \]

Let $T''$ be the graph obtained from $T'$ by replacing each family of parallel edges with a single edge. 
Since $T''$ is a simple planar graph
with $n_T$ vertices, its number of edges satisfies $m<3n_T$. 
Since exactly $m$ terms in the sum
defining $M_1$ are nonzero, the Cauchy--Schwarz inequality gives
\[
M_1^2\leq mM_2<3n_TM_2.
\]

Since $\sum_{w\in V'\setminus\{u\}}m_{u,w}=d_u$ for every $u\in V'$, we have that
\[
\sum_{\{u,w\}\subset V'}m_{u,w}
\left(\frac{1}{d_u}+\frac{1}{d_w}\right)
=\sum_{u\in V'}\frac{d_u}{d_u}=n_T.
\]
It follows that
\[ n_T-2M_1 = \sum_{\{u,w\} \subset V'} m_{u,w}\cdot \left(\frac{1}{d_u}+\frac{1}{d_w}-\frac{2}{\sqrt{d_ud_w}}\right) = \sum_{\{u,w\} \subset V'} m_{u,w} \cdot \left(\frac{1}{\sqrt{d_u}}-\frac{1}{\sqrt{d_w}}\right)^2 \ge 0.\]
This implies that $M_1\le n_T/2$.

For every $x,y,z\in\mathbb{R}$, we have that $(x-y)^2\leq 2(x-z)^2+2(y-z)^2$.
Indeed, this follows by substituting $X=x-z$ and $Y=y-z$ into $(X-Y)^2\leq 2X^2+2Y^2$.
Applying this inequality with $z=1/\sqrt{D}$ and grouping terms by vertex gives
\begin{align*}
n_T-2M_1
&=\sum_{\{u,w\}\subset V'}m_{u,w}
\left(\frac{1}{\sqrt{d_u}}
-\frac{1}{\sqrt{d_w}}\right)^2\\
&\leq 2\sum_{u\in V'}d_u
\left(\frac{1}{\sqrt{d_u}}
-\frac{1}{\sqrt{D}}\right)^2 =2\sum_{u\in V'}
\left(\sqrt{\frac{d_u}{D}}-1\right)^2.
\end{align*}

Combining this with $M_2>M_1^2/(3n_T)$ leads to
\begin{align*}
M_2+\sum_{u\in V'}
\left(\sqrt{\frac{d_u}{D}}-1\right)^2
&>\frac{M_1^2}{3n_T}-M_1+\frac{n_T}{2}\\
&=\frac{n_T}{12}
+\frac{(n_T/2-M_1)(5n_T/2-M_1)}{3n_T} \ge \frac{n_T}{12},
\end{align*}
where the last inequality follows from
$M_1\leq n_T/2$.

\paragraph{Wrapping up.}
Combining the above with \eqref{eq:LogBound} gives
\[
\log\st(T')
<\sum_{u\in V'}\frac{d_u}{D}
+n_T\log D-\frac{13n_T}{12}.
\]

Since $T$ has at most $3n-6$ edges and we
contracted $n-n_T$ edges, $T'$ has at most
$2n+n_T-6$ edges. Thus,
$\sum_{u\in V'}d_u<4n+2n_T$. Substituting
this into the above inequality gives
\[
\log\st(T')
<\frac{4n}{D}
+n_T\left(\log D+\frac{2}{D}-\frac{13}{12}\right)
=\frac{4n}{D}+n_T\log\lambda_D.
\]
Exponentiating completes the proof.
\end{proof}

\end{document}